\documentclass[11pt]{article}
\usepackage{amsmath,amssymb,amsthm}
\usepackage[hidelinks]{hyperref}
\usepackage[hmargin=1in,vmargin=0.80in]{geometry}
\newtheorem{theorem}{Theorem}
\newtheorem{lemma}[theorem]{Lemma}
\theoremstyle{remark}

\newcommand{\Cerny}{\v{C}ern\'y}
\newcommand{\Fp}{\mathbb F_p}
\newcommand{\one}{\mathbf 1}

\title{Every finite \(p\)-group is a \Cerny{} group}
\author{xinping su}
\date{}
\hypersetup{pdftitle={Every finite p-group is a Cerny group},pdfauthor={xinping su}}
\begin{document}
\maketitle
\begin{abstract}
Let \(G\) be a finite \(p\)-group of order \(n\). Take any generating set of \(G\), acting on \(G\) by translations, and adjoin arbitrary transformations of \(G\). If the resulting automaton is synchronizing, then it has a reset word of length at most \((n-1)^2\). The proof uses two extension estimates. A subset of size prime to \(p\) has translates spanning the full permutation module in characteristic \(p\), which gives an extension of length at most \(D+1\), where \(D\) is the directed diameter of the chosen Cayley graph. At the remaining cardinalities a bound of \(D+n-1\) suffices. Pairing successive extensions and bounding \(D\) by a coset argument yields the result. A Lean~4 formalization accompanies the proof.
\end{abstract}

\section{The result}
A word in the alphabet of a finite deterministic automaton is a \emph{reset word} if it sends all states to one state. The \Cerny{} conjecture asks whether every synchronizing \(n\)-state automaton has a reset word of length at most \((n-1)^2\). In the terminology of Steinberg~\cite{steinberg}, a finite group \(G\) of order \(n\) is a \emph{\Cerny{} group} if this bound holds for every synchronizing automaton on \(G\) whose alphabet contains the translations associated to a generating set of \(G\). The quantifier ranges over all generating sets. Additional letters may be arbitrary transformations.

\begin{theorem}\label{thm:main}
Let \(p\) be prime and let \(G\) have order \(n=p^e\), with \(e\geq 1\). Suppose the alphabet contains the maps \(x\mapsto ax\), for \(a\) in a generating set \(A\) of \(G\). If the automaton is synchronizing, it has a reset word of length at most \((n-1)^2\).
\end{theorem}

In particular the theorem applies to nonabelian \(p\)-groups. Left and right translations give equivalent formulations by relabelling states via inversion and inverting the generators. The group of order one satisfies the bound by the empty word.

Two results locate the theorem in the literature. Dubuc~\cite{dubuc} proved the bound whenever one letter acts as a full cycle. Steinberg~\cite[Theorem~5.2]{steinberg} proved that every elementary abelian \(p\)-group is a \Cerny{} group, using rational representations. Ara\'ujo, Cameron and Steinberg~\cite[\S9.2]{acs} discuss these and other examples. Our proof works in characteristic \(p\). It applies the short extension estimate only at cardinalities where the translates of a subset necessarily span. The ordering of the remaining cardinalities makes this sufficient for the exact quadratic bound.

\section{Two extension estimates}
Write \(xw\) for the result of reading a word \(w\) from \(x\), from left to right, and put \(w^{-1}(S)=\{x:xw\in S\}\). A word \emph{extends} \(S\) if \(|w^{-1}(S)|>|S|\). Write \(D\) for the maximum, over \(g\in G\), of the least length of a word over the translation letters that acts as left multiplication by \(g\). Positive words suffice, since in a finite group each inverse is a nonnegative power of its generator. Throughout the proof lengths count letters in the given alphabet.

\begin{lemma}\label{lem:module}
Let a finite \(p\)-group act transitively on a finite set \(X\). If \(S\subseteq X\) and \(p\nmid |S|\), then the indicators of the translates \(gS\) span \(\Fp^X\).
\end{lemma}
\begin{proof}
Let \(U\) be their common annihilator for the coordinate dot product. It is a \(G\)-invariant subspace. If \(U\ne0\), the cardinality of \(U\) is divisible by \(p\). Every nonsingleton orbit of \(G\) on \(U\) has cardinality divisible by \(p\). Consequently the number of fixed vectors is divisible by \(p\). One fixed vector is zero, so there is also a nonzero fixed vector. Transitivity on \(X\) makes this a constant vector with value \(c\ne0\). Its dot product with \(\one_S\) is \(c|S|\ne0\), a contradiction. Thus \(U=0\), which proves the assertion.
\end{proof}

\begin{lemma}\label{lem:fast}
Under the hypotheses of Theorem~\ref{thm:main}, every nonempty proper \(S\subset G\) with \(p\nmid |S|\) has an extension of length at most \(D+1\).
\end{lemma}
\begin{proof}
There is a singular letter \(b\), since compositions of permutations are permutations. Write \(c(y)=|\{x:xb=y\}|\). The vector \(z(y)=c(y)-1\) in \(\Fp^G\) is nonzero, as \(b\) omits a state. By Lemma~\ref{lem:module}, for some \(g\) the integer \(B(g)=\sum_{s\in S}c(gs)\) differs from \(|S|\) modulo \(p\). On the other hand
\[
  \sum_{g\in G}B(g)=\sum_{s\in S}\sum_{g\in G}c(gs)=n|S|.
\]
The integers \(B(g)\) have mean \(|S|\) and are not all equal. Choose \(g\) with \(B(g)>|S|\). The word consisting of \(b\) followed by a word for left multiplication by \(g^{-1}\) takes exactly \(B(g)\) states into \(S\). Its length is at most \(1+D\).
\end{proof}

\begin{lemma}\label{lem:slow}
For any finite regular group of translations of directed diameter \(D\) contained as above in a synchronizing alphabet, every nonempty proper \(S\) has an extension of length at most \(D+n-1\).
\end{lemma}
\begin{proof}
For \(g\in G\) put \(f_g(x)=\one_S(gx)-|S|/n\), a real-valued function on the states. For every \(x\) we have \(\sum_g f_g(x)=0\). Let
\[
 V_t=\operatorname{span}_{\mathbb R}
 \{\,x\mapsto f_g(xu):g\in G,\ |u|\le t\,\},
 \qquad L(f)=\sum_{x\in G} f(x).
\]
The space \(V_0\) has dimension at least one. If \(V_t=V_{t+1}\), pullback by every letter preserves \(V_t\), so all later spaces agree with it. Some \(V_t\) contains a function on which \(L\) is nonzero: choose a reset word \(u\) ending at \(y\), and choose \(g\) with \(gy\in S\). The resulting function is the positive constant \(1-|S|/n\).
Since \(\ker L\) has dimension \(n-1\), at least one of the displayed generating functions has nonzero sum with \(|u|\le n-1\). For this same \(u\), summing the readings \(L(x\mapsto f_g(xu))\) over all \(g\) gives zero. Thus one reading is strictly positive. Append to \(u\) a translation word for that \(g\); the resulting word extends \(S\).
\end{proof}

\section{Diameter and the total length}
\begin{lemma}\label{lem:diam}
If \(A\) contains an element \(a\) of order \(h\) with \(1<h<n\), then
\[
 D\le h+n/h-2\le n/2.
\]
\end{lemma}
\begin{proof}
Put \(H=\langle a\rangle\). On the \(n/h\) left cosets of \(H\), the directed graph of left multiplication by the generators is strongly connected. A shortest path from \(H\) to \(gH\) has at most \(n/h-1\) edges. Its word acts by a group element \(v\) with \(vH=gH\), so \(g=va^j\) for some \(0\le j<h\). Reading \(j\) copies of the letter for \(a\) followed by that word acts by \(g\) on every state. The final inequality is equivalent to \((h-2)(n/h-2)\ge0\).
\end{proof}

\begin{proof}[Proof of Theorem~\ref{thm:main}]
If a generator has order \(n\), its letter is a full cycle, and the result follows from Dubuc's theorem. Otherwise some generator has order strictly between \(1\) and \(n\), since \(G\) is nontrivial. Lemma~\ref{lem:diam} gives \(2D\le n\).

Choose a singular letter and an output with at least two preimages. Starting with that singleton, read the letter backwards. This costs one letter and gives a set of size at least two. We now prepend words to enlarge the current inverse image. We group expansions so that each group of steps costs at most \(n\) times its net increase in size.

At size \(k\) with \(p\nmid k\), Lemma~\ref{lem:fast} gives an increase of at least one at cost \(D+1\le n\). At size \(k\) divisible by \(p\), apply Lemma~\ref{lem:slow}. If the increase is at least two, its cost \(D+n-1\) is at most \(2n\). If the increase is exactly one, the new size \(k+1\) is prime to \(p\). It is still below \(n\), since \(p\mid n\) and \(k<n\). Use Lemma~\ref{lem:fast} at once. These two extensions together gain at least two states at cost
\[
 (D+n-1)+(D+1)=n+2D\le 2n.
\]
The sizes strictly increase, so this procedure reaches \(G\). Prepending each extension gives an actual word whose inverse image of the initial singleton is \(G\). The total cost is at most \(1+n(n-2)=(n-1)^2\).
\end{proof}

\section{Formal verification}
The main Lean declaration is \texttt{Cerny71.AllPGroups.labelled}. Its inputs include a bijection between the state type and the group, the actual translation letters, a proof that their group elements generate \(G\), and a word witnessing synchronizability. Its conclusion supplies a list of letters of the original alphabet, a common output, and the length bound. The formalization of the full-cycle branch specializes a formal proof for one-cluster automata; see Zhu~\cite{zhu} for the one-cluster theorem. The other branch follows Lemmas~\ref{lem:module}--\ref{lem:diam} and the grouping argument above. The accompanying source targets Lean~4.35.0 and pins mathlib in its Lake manifest. The source is available at \url{https://github.com/piggy20060821/my-result/tree/main/cerny/cerny-p-groups}.

\paragraph{AI disclosure.}
OpenAI Codex contributed to the choice of subproblem, conceptual approach, technical proof, exposition, and error checking. Codex helped formulate the finite $p$-group case of the broader synchronization question and develop the modular extension argument. It derived the short extension at sizes prime to $p$ and the pairing of expansion costs at the remaining sizes. It drafted the exposition, wrote the Lean formalization, and used Lean to check the resulting theorem.
\paragraph{Acknowledgment.}
I thank Benjamin Steinberg for alerting me to John Thompson's related proof and for putting us in touch.
\end{document}